\documentclass[11pt]{article}
\usepackage[margin=1in,top=0.87in,bottom=0.87in]{geometry}
\usepackage{amsmath,amssymb,amsthm,booktabs}
\usepackage[hidelinks]{hyperref}
\hypersetup{pdftitle={A Counterexample to the Unimodality of the Shifted Vertex-Nullity Interlace Polynomial},pdfauthor={Qingying Deng and Chaoyang Zhang}}
\newtheorem{theorem}{Theorem}
\newcommand{\F}{\mathbb F_2}
\newcommand{\E}{\mathbb E}
\newcommand{\V}{\operatorname{Var}}
\newcommand{\rk}{\operatorname{rank}}
\newcommand{\rad}{\operatorname{rad}}
\newcommand{\im}{\operatorname{im}}
\newcommand{\one}{\mathbf 1}
\makeatletter
\renewcommand{\@fnsymbol}[1]{\ensuremath{\ast}}
\makeatother
\title{A Counterexample to the Unimodality of the Shifted Vertex-Nullity Interlace Polynomial}
\author{Qingying Deng \qquad Chaoyang Zhang\thanks{Corresponding author.
\texttt{202521511267@smail.xtu.edu.cn}.}\\[4pt]
\small School of Mathematics and Computational Science, Xiangtan University, P.R. China}
\date{}
\begin{document}
\maketitle

\begin{abstract}
Let \(q_G(x)\) be the vertex-nullity interlace polynomial of a graph \(G\).
We disprove Arratia, Bollob\'as and Sorkin's conjecture that
\(xq_G(1+x)\) has a unimodal coefficient sequence.
We give an explicit connected graph on \(2976\) vertices and show,
by a separate probabilistic argument, that a connected counterexample
exists on \(84\) vertices. In each case the coefficient of \(x^4\)
in \(q_G(1+x)\) is smaller than both adjacent coefficients.
The numerical inequalities in the proofs are verified by integer arithmetic.
\end{abstract}

\section{Introduction}
For a finite simple graph \(G\), let \(A_G\) be its adjacency matrix over
\(\F\). Write \(q_G(x)\) for its vertex-nullity interlace polynomial.
By the induced-subgraph expansion \cite[Corollary~10]{ABS2},
\[
 F_G(x):=q_G(1+x)=\sum_{S\subseteq V(G)}x^{\nu(A_G[S])},
\]
where \(\nu\) is nullity and \(A_G[S]\) is the principal submatrix on \(S\).
Write \(c_k(G)=[x^k]F_G(x)\). A strict valley \(c_i>c_j<c_k\), with
\(i<j<k\), rules out unimodality.

Arratia, Bollob\'as and Sorkin \cite[Conjecture~57]{ABS} conjectured
unimodality for both \(q_G(x)\) and \(xq_G(1+x)\). Danielsen and Parker
\cite[Section~4]{DP} disproved the first assertion and restated the second
as a separate conjecture. Multiplication by \(x\) only shifts the indices
and inserts an initial zero, so it suffices to find a strict valley in
\(F_G\).

\begin{theorem}\label{thm:main}
There exists a connected simple graph \(G\) on \(84\) vertices such that
\(c_3(G)>c_4(G)<c_5(G)\). In particular, the shifted assertion of
Conjecture~57 in \cite{ABS} is false.
\end{theorem}

\begin{theorem}\label{thm:explicit}
The graph \(H\) defined in Section~\ref{sec:explicit} is connected, has
\(2976\) vertices, and satisfies \(c_3(H)>c_4(H)<c_5(H)\).
\end{theorem}

Theorem~\ref{thm:main} gives an upper bound on the order of a smallest
counterexample. It does not specify a graph of that order.
The construction in Theorem~\ref{thm:explicit} gives a counterexample
whose adjacency is specified without a search. Neither result asserts
failure of unimodality within the class of circle graphs.
The companion file \texttt{verify.py} verifies the arithmetic for both
theorems using the Python standard library. It also reproduces the
full coefficient sequence of the explicit graph.

\section{The explicit graph}\label{sec:explicit}
Let \(m=81\), \(n=29\), and let \(A=\{a_1,\ldots,a_m\}\) and
\(B=\{b_1,\ldots,b_n\}\) be independent sets with no edges between them.
Add a clique with the following vertices. The table specifies all
neighbors of each clique vertex outside the clique.
\[
\begin{array}{lll}
\toprule
\text{vertex}&\text{range}&\text{neighbors in }A\cup B\\
\midrule
z&\text{one vertex}&\varnothing\\
u_i&1\le i\le m&\{a_i\}\\
v_j&1\le j\le n&\{b_j\}\\
w_{ij}&1\le i\le m,\ 1\le j\le n&\{a_i,b_j\}\\
t_{jk}&1\le j<k\le n&\{b_j,b_k\}\\
\bottomrule
\end{array}
\]
Each vertex outside the clique has a neighbor in it. Thus \(H\) is
connected and has \(N=2(m+n)+mn+\binom n2+1=2976\) vertices.

Choose \(S\subseteq V(H)\) uniformly and put \(T=S\cap(A\cup B)\).
Let \(l\) be the number of chosen clique vertices and let \(X\) be
their incidence matrix into \(T\), with rows indexed by \(T\).
Put \(M=XX^\top\) and \(p=X\one=\operatorname{diag}M\). The nullity
of \(A_H[S]\) equals the nullity of
\[
 \begin{pmatrix}1+l&p^\top\\p&M\end{pmatrix}.
\]
Indeed, if \(z'\) and \(y\) are the clique and \(T\) coordinates of a
kernel vector, the clique equations give
\(z'=X^\top y+t\one\), where \(t=\one^\top z'\). Substituting this
identity into the equations on \(T\) and the definition of \(t\) gives
the displayed system in \((t,y)\). The same identity reconstructs
\(z'\) from its solution.

Conditional on \(T\), the off-diagonal entries of \(M\) corresponding
to pairs that meet \(B\) are independent fair bits. Other off-diagonal
entries vanish. The singleton vertices make the diagonal entries independent
fair bits even after all pair choices are fixed. The choice of \(z\)
makes \(1+l\) a fair bit independent of \(M\). Over \(\F\), the
off-diagonal terms of \(y^\top My\) cancel and \(y_i^2=y_i\), so
\(p^\top y=y^\top My=0\) for \(y\in\ker M\). Thus \(p\in\im M\).
Eliminating the border with any solution of \(M u=p\) leaves \(M\)
and an independent fair scalar. The nullity is therefore distributed as
\(\nu(M)+\xi\), with \(\xi\) an independent fair bit.

Let \(j\) be the number of chosen \(A\)-vertices having zero diagonal
entry in \(M\), and let \(b=|T\cap B|\). Then \(j\) and \(b\) are
independent with laws \(\mathrm{Bin}(m,1/4)\) and \(\mathrm{Bin}(n,1/2)\).
Eliminate the diagonal ones on the \(A\) side. The remaining matrix
has the form
\[
 \begin{pmatrix}0&R\\R^\top&W\end{pmatrix},
\]
where \(R\) is uniform of size \(j\times b\) and \(W\) is an independent
uniform symmetric matrix of order \(b\). To see the independence, condition on \(T\) and on the diagonal of
the \(A\)-block. The diagonal at \(a_i\in T\) is the sum of the selection
bit for \(u_i\) and those for the \(w_{ij}\). The bit for \(u_i\) masks
that sum, so the \(w_{ij}\) bits retain their joint uniform law.
Even after fixing all \(u_i\) and \(w_{ij}\) bits, the original
\(B\)-block is uniform: the \(t_{jk}\) bits give its off-diagonal entries,
and the independent \(v_j\) bits mask its diagonal, including the
contributions from the \(w_{ij}\) bits. The off-diagonal \(A\)-entries
are zero. Eliminating the unit diagonal
entries therefore leaves the surviving cross rows unchanged and adds
\(\sum_i r_i r_i^\top\) to the \(B\)-block, where \(r_i^\top\) runs over the
eliminated cross rows. Conditional on all cross rows, this addition is
a fixed translation of a uniform symmetric matrix. This gives the
stated law of \(W\).
If \(r=\rk R\) and \(K=\ker R\), the nullity of the block matrix is
\begin{equation}\label{eq:block}
 j-r+\nu(W|_K).
\end{equation}
To see this, a kernel vector \((u,y)\) requires \(y\in K\) and
\(R^\top u=Wy\). The latter equation has a solution precisely when
\(y\) belongs to the radical of the restricted form \(W|_K\), since
\(\im R^\top=K^\perp\). The space of solutions for \(u\) then has
dimension \(j-r\). The restriction of a uniform symmetric form
to a fixed subspace is uniform, since every form on the subspace
extends to the ambient space.

Let \(R_{j,b,r}\) count \(j\times b\) binary matrices of rank \(r\),
and let \(S_{s,d}\) count symmetric binary matrices of order \(s\) and
nullity \(d\). A rank factorisation gives
\[
 R_{j,b,r}=\prod_{i=0}^{r-1}
   \frac{(2^j-2^i)(2^b-2^i)}{2^r-2^i}.
\]
Set \(S_{0,0}=1\) and take out-of-range entries to be zero.
Each matrix counted by \(S_{s,d}\) contributes \(2^{s-d}\) extensions
to each of \(S_{s+1,d}\) and \(S_{s+1,d+1}\), and
\(2(2^s-2^{s-d})\) extensions to \(S_{s+1,d-1}\). The first two terms
come from border vectors in its image, for which the new diagonal
bit changes the nullity by zero or one. A border vector outside the
image pairs the new coordinate with a radical vector, reducing the
nullity by one for either diagonal bit.

Put \(\Lambda=mn+\binom{n+1}{2}\). By \eqref{eq:block} and the independent bit
\(\xi\), the coefficient of \(x^k\) is
\begin{equation}\label{eq:explicit}
 \sum_{j=0}^{m}\sum_{b=0}^{n}\sum_{r=0}^{\min(j,b)}
 \binom mj3^{m-j}\binom nb R_{j,b,r}
 2^{\Lambda-jb-\binom{s+1}{2}}
 \bigl(S_{s,k-j+r}+S_{s,k-1-j+r}\bigr), \qquad s=b-r.
\end{equation}
The power of \(2\) in \eqref{eq:explicit} comes from multiplying the
probability by \(2^N\) and dividing by the denominators
\(2^{2m+n}\), \(2^{jb}\), \(2^{\binom{s+1}{2}}\), and \(2\) for the two
binomial choices together, the cross matrix, the restricted symmetric
form, and \(\xi\), respectively. Here \(N-(2m+n)-1=\Lambda\).
The exact integer calculation in \eqref{eq:explicit} gives
\[
\begin{array}{cr}
\toprule
 k & \lfloor 10^{12}c_k(H)/2^{2976}\rfloor\\
\midrule
3&87\,763\,332\,120\\
4&87\,660\,308\,069\\
5&88\,049\,150\,884\\
\bottomrule
\end{array}
\]
These floors prove both strict inequalities in Theorem~\ref{thm:explicit}.

\section{A random graph on 84 vertices}
Let \(A\) and \(B\) have sizes \(48\) and \(36\). Fix a \(12\)-subset
\(C\subset B\). The graph induced by \(A\) has no edges, and that
induced by \(B\) has just the edges of the clique on \(C\).
Choose the entries of the \(48\times36\) cross matrix \(R\)
independently and uniformly over \(\F\). For \(\ell=3,5\) and
\(S\subseteq A\cup B\), put
\[
 f_{\ell,S}(R)=\one_{\{\nu(A_G[S])=\ell\}}
                 -\one_{\{\nu(A_G[S])=4\}},\qquad
 D_\ell(R)=2^{-84}\sum_{S\subseteq A\cup B} f_{\ell,S}(R).
\]
Thus \(D_\ell=(c_\ell-c_4)/2^{84}\).

\subsection{Means and second moments for a single subset}\label{sub:means}
Fix \(S\), and let \(a=|S\cap A|\), \(b=|S\cap B|\), \(p=|S\cap C|\).
On \(S\cap B\) the alternating form \(W\) has rank \(2\lfloor p/2\rfloor\).
Take the rows of \(R[S\cap A,S\cap B]\) in order. After any number
of rows let \(d\) be their common kernel dimension and \(2s\)
the rank of \(W\) on that kernel. The initial state is
\((b,\lfloor p/2\rfloor)\). The next row restricts to a uniform
functional on the current kernel. The possible transitions are
\[
\begin{array}{clc}
\toprule
\text{next state}&\text{restriction of the row}&\text{number}\\
\midrule
(d,s)&\text{zero}&1\\
(d-1,s-1)&\text{nonzero and vanishes on the radical}&2^{2s}-1\\
(d-1,s)&\text{nonzero on the radical}&2^d-2^{2s}\\
\bottomrule
\end{array}
\]
The middle case cuts the nondegenerate quotient by a hyperplane,
decreasing the rank by two. In the last case the new hyperplane
surjects onto the old nondegenerate quotient, leaving its rank
unchanged. Each functional has \(2^{b-d}\) extensions to a row.
By \eqref{eq:block}, the terminal nullity is \(a-b+2d-2s\).
Weighting the terminal distributions by
\(2^{-84}\binom{48}{a}\binom{12}{p}\binom{24}{b-p}\) gives
\(\mu_\ell=\E_R D_\ell\) and \(M_\ell=\E_{R,S} f_{\ell,S}^2\),
where \(S\) is uniform and independent of \(R\).

\subsection{The rank-one part of the variance}\label{sub:one}
Use the characters \(\chi_U(R)=(-1)^{\langle U,R\rangle}\) of
the binary matrix space, where \(\langle U,R\rangle\) is the sum of
entrywise products in \(\F\). Fourier coefficients use the uniform
probability measure. By Parseval,
\(\V(D_\ell)=\sum_{U\ne0}\widehat D_\ell(U)^2\).
We write \(V_{1,\ell}\) for the sum over rank-one frequencies.
A local function \(f_{\ell,S}\) has zero Fourier coefficient at \(U\)
unless \(U\) is supported on \((S\cap A)\times(S\cap B)\).
In the next calculation write \(R_S\) for that submatrix and
\(f=f_{\ell,S}\).

For nonzero local vectors \(u,v\), a rank-one frequency is \(uv^\top\).
Invariance under invertible row operations makes its coefficient
independent of the choice of nonzero \(u\) with \(v\) fixed. The identity
\[
 \sum_u(-1)^{u^\top R_Sv}=2^a\one_{\{R_Sv=0\}}
\]
then gives
\begin{equation}\label{eq:fourier}
 \widehat f(uv^\top)=
 \frac{\E[f\mid R_Sv=0]-\E[f]}{2^a-1}.
\end{equation}
If \(v\in\rad W\), the conditioning leaves a zero direction that
can be deleted, and the smaller instance has one less column and
the same form rank. Add one to the resulting nullity.
If \(v\notin\rad W\), take \(v\) and a symplectic partner as a
nondegenerate two-dimensional block of \(W\). The column of \(R_S\)
corresponding to \(v\) is zero. Eliminating the two-dimensional block
therefore gives no correction; the smaller instance has two fewer
columns and form rank two less, with unchanged nullity. The remaining
columns are uniform in both cases.

To sum \eqref{eq:fourier}, classify a global frequency \(uv^\top\)
by \(i=|\operatorname{supp}u|\), \(j=|\operatorname{supp}v\setminus C|\)
and \(g=|\operatorname{supp}v\cap C|\), with \(j+g>0\).
For a subset \(S\) containing the supports, the local vector \(v\)
belongs to the radical exactly when \(g=0\), or \(p=g\) is odd:
on the chosen clique coordinates the only possible nonzero radical
vector is the all-ones vector, and it occurs when \(p\) is odd.
For a fixed frequency of type \((i,j,g)\), there are
\[
 \binom{48-i}{a-i}\binom{24-j}{b-p-j}\binom{12-g}{p-g}
\]
such subsets of type \((a,b,p)\). Summing \eqref{eq:fourier} over
all subsets containing the supports and dividing by \(2^{84}\) gives
\(\widehat D_\ell(uv^\top)\). Square this value and multiply by \(\binom{48}{i}\binom{24}{j}\binom{12}{g}\), the number
of frequencies of that type. Summing the resulting terms gives
\(V_{1,\ell}\). Over \(\F\), the decomposition into two nonzero
vectors of a rank-one matrix is unique.

\subsection{Higher-rank frequencies}\label{sub:high}
Let \(U_0=A\cup(B\setminus C)\), so that \(|U_0|=72\).
We prove the bound
\begin{equation}\label{eq:higher}
 V_{\ge2,\ell}\ \le\ (3/4)^{72}M_\ell.
\end{equation}
For fixed \(S,T\), a frequency entering the Fourier inner product
of \(f_{\ell,S}\) and \(f_{\ell,T}\) must be supported on their
common cross rectangle. Consider the squared Fourier mass of
\(f_{\ell,S}\) on frequencies of rank \(r\) in this rectangle.

Write \(a=|S\cap A|\). The function is invariant under invertible
row operations and under \(R_S\mapsto R_SP\) whenever \(P^\top WP=W\).
For the local frequency matrix \(U\), the latter gives
\(\widehat f_{\ell,S}(U)=\widehat f_{\ell,S}(UP^{-\top})\);
thus the column-side frequency space \(\im U^\top\) transforms by
\(P^{-1}\). The row-side space \(\im U\) transforms under the full
group \(\mathrm{GL}(a,\F)\). Each action leaves the other space unchanged.

Let \(L=\rad W\), and choose a complement \(N\) to \(L\) contained in
\(\F^{S\cap C}\). Such a complement exists because \(W\) vanishes on
the coordinates outside \(C\) and its restriction to the clique space
splits into its radical and a nondegenerate subspace. Put
\(e=|(S\setminus T)\cap(B\setminus C)|\). It suffices on the column
side to impose the \(e\) excluded coordinates outside \(C\): ignoring
those inside \(C\) can only increase the mass. These \(e\) coordinate
functionals vanish on \(N\) and are independent on \(L\), which contains
the corresponding coordinate vectors. The isometry group contains
all block maps \(l+n\mapsto Gl+Hn+n\), with \(G\) invertible on \(L\)
and \(H:N\to L\) arbitrary. Their inverses run over the same subgroup.

Fix a rank-\(r\) frequency. Choose a basis of \(\im U^\top\) whose first
\(r_0\) vectors span \(\im U^\top\cap L\). Under an independent uniform
choice of \(G\) and \(H\), the first \(r_0\) images are uniformly
ordered independent vectors in \(L\). The chance that they all satisfy
the \(e\) coordinate constraints is at most \(2^{-er_0}\): each factor
in the count is \((2^{\dim L-e}-2^i)/(2^{\dim L}-2^i)\), or the
probability is zero if there is not enough room. The other basis vectors
have independent projections onto \(N\). Conditional on \(G\), the
uniform map \(H\) gives independent uniform \(L\)-components for their
images. Their additional chance of meeting the constraints is
\(2^{-e(r-r_0)}\). Hence the column probability is at most \(2^{-er}\).

The same count gives \(2^{-r|(S\setminus T)\cap A|}\) as an upper
bound for the independent row constraints. These bounds hold from every starting frequency. A uniform
element of a full orbit remains uniform under an independent action
of the two subgroups. With \(d_S=|(S\setminus T)\cap U_0|\), at most
a fraction \(2^{-rd_S}\) of that orbit lies in the common rectangle.
Fourier coefficients are constant on each orbit, so the rank-\(r\)
mass in the common rectangle is at most \(2^{-rd_S}\) times the total
rank-\(r\) mass of
\(f_{\ell,S}\). For \(r\ge2\) we have \(2^{-rd_S}\le 2^{-2d_S}\).
Summing over these ranks and applying Parseval gives the bound
\(2^{-2d_S}\E_R f_{\ell,S}^2\).

By Cauchy--Schwarz on the common rectangle and the arithmetic--geometric
mean inequality, the absolute value of the higher-rank inner product is
at most
\[
 2^{-|(S\triangle T)\cap U_0|}
 \frac{\E_R f_{\ell,S}^2+\E_R f_{\ell,T}^2}{2}.
\]
For each fixed \(S\), the average over uniform \(T\) of the weight
\(2^{-|(S\triangle T)\cap U_0|}\) is \((3/4)^{72}\).
Averaging the inner products over \(S,T\) proves \eqref{eq:higher}.

\newpage
\subsection{The probability of a strict valley}
Set \(V_\ell=V_{1,\ell}+(3/4)^{72}M_\ell\). The recurrences above,
evaluated with exact integer and rational arithmetic, give the
following values. The displayed values are rounded; the inequalities
used below are checked on the fractions.
\[
\begin{array}{rcccc}
\toprule
\ell &\mu_\ell & V_{1,\ell} &(3/4)^{72}M_\ell
 & V_\ell/(V_\ell+\mu_\ell^2)\\
\midrule
3 &1.315367\cdot10^{-4}&9.253452\cdot10^{-11}
  &1.850711\cdot10^{-10}&0.015791441\\
5 &2.032032\cdot10^{-4}&4.316674\cdot10^{-11}
  &1.851435\cdot10^{-10}&0.005498823\\
\bottomrule
\end{array}
\]
The means are strictly positive and
\(\V(D_\ell)=V_{1,\ell}+V_{\ge2,\ell}\le V_\ell\).
Cantelli's inequality bounds \(\Pr(D_\ell\le0)\) by
\(V_\ell/(V_\ell+\mu_\ell^2)\), since
\(t/(t+\mu_\ell^2)\) is increasing for \(t\ge0\).
The exact bounds are less than \(15792/10^6\) for \(\ell=3\) and
\(5499/10^6\) for \(\ell=5\).

For connectivity, fix a vertex \(b_0\in B\). It suffices that each
other vertex of \(B\) have a common neighbor in \(A\) with \(b_0\),
and that every vertex of \(A\) have a neighbor in \(B\).
The probability that either condition fails is at most
\(35(3/4)^{48}+48\,2^{-36}<36/10^6\).
By the union bound, the probability of obtaining a connected
graph with \(D_3,D_5>0\) is greater than
\(1-(15792+5499+36)/10^6>0.9786\).
This proves Theorem~\ref{thm:main}.

\section*{Acknowledgements}
The authors used ChatGPT (GPT-6.2 Sol) to assist in searching for counterexamples and verifying the computations.

\end{document}